\documentclass[reqno,12pt]{amsart}
\usepackage{epsf}
\usepackage{graphics}
\usepackage{graphicx}
\usepackage{amssymb}
\usepackage{amsmath}
\usepackage{hyperref}
\usepackage{tikz}
\usepackage{array}
\usepackage[pass]{geometry}
\usepackage{changepage}
\usepackage{tabularx}
\usepackage{booktabs}

\newcolumntype{t}{>{\hsize=.6\hsize}X}
\newcolumntype{s}{>{\hsize=.75\hsize}X}

\graphicspath{{Figures/}}

\date{}

\theoremstyle{plain}
\newtheorem{theorem}{Theorem}
\newtheorem{corollary}{Corollary}
\newtheorem{proposition}{Proposition}
\newtheorem{lemma}{Lemma}
\newtheorem{rem}{Remark}

\theoremstyle{definition}

\theoremstyle{remark}

\newtheorem*{remark}{Remark}

\def\Z{{\mathbb Z}}

\def\R{{\mathbb R}}

\newcommand{\KP}[1]{%
  \begin{tikzpicture}[
    baseline=-0.5ex,
    x=1.15em, y=1.15em
  ]
    \useasboundingbox (-0.35,-0.35) rectangle (0.35,0.35);
    #1
  \end{tikzpicture}%
}

\colorlet{KPcolor}{black}

\newcommand{\KProt}[2]{%
  \KP{%
    \begin{scope}[rotate=#1]
      #2
    \end{scope}
  }%
}

\newcommand{\drawKPcirc}{%
  \draw[color=KPcolor,thick] (-0.3,0.3) -- (0.3,-0.3);

  \draw[color=white, line width=3pt] (-0.05,-0.05) -- (0.05,0.05);

  \draw[color=KPcolor,thick] (-0.3,-0.3) -- (0.3,0.3);
}

\newcommand{\drawKPX}{%
  \draw[color=KPcolor,thick] (-0.3,-0.3) -- (0.3,0.3);
  \draw[color=KPcolor,thick] (-0.3,0.3) -- (0.3,-0.3);
}

\newcommand{\drawKPfourdots}{%
  \filldraw[color=KPcolor] (-0.25,0.25) circle (0.04);
  \filldraw[color=KPcolor] (0.25,0.25) circle (0.04);
  \filldraw[color=KPcolor] (-0.25,-0.25) circle (0.04);
  \filldraw[color=KPcolor] (0.25,-0.25) circle (0.04);
}

\newcommand{\drawKvertical}{%
  \draw[color=KPcolor,thick] (0.3,0.3) .. controls (0.05,0) .. (0.3,-0.3);
  \draw[color=KPcolor,thick] (-0.3,0.3) .. controls (-0.05,0) .. (-0.3,-0.3);
}

\newcommand{\drawKhorizontal}{%
  \draw[color=KPcolor,thick] (-0.3,-0.3) .. controls (0,-0.05) .. (0.3,-0.3);
  \draw[color=KPcolor,thick] (-0.3,0.3) .. controls (0,0.05) .. (0.3,0.3);
}

\newcommand{\drawKPfaceLeft}{
  \filldraw[color=KPcolor] (0.2,0.15) circle (0.04);
  \filldraw[color=KPcolor] (0.2,-0.15) circle (0.04);
  \draw[color=KPcolor,thick] (-0.3,0.25) .. controls (-0.05,0) .. (-0.3,-0.25);
}

\newcommand{\drawKPfaceRight}{
  \filldraw[color=KPcolor] (-0.2,0.15) circle (0.04);
  \filldraw[color=KPcolor] (-0.2,-0.15) circle (0.04);
  \draw[color=KPcolor,thick] (0.3,0.25) .. controls (0.05,0) .. (0.3,-0.25);
}

\newcommand{\drawKPbrokenX}{%
  \draw[color=KPcolor,thick] (-0.3,-0.3) -- (0.3,0.3);
  \draw[color=KPcolor,thick] (-0.3,0.3) -- (0,0);
  \filldraw[color=KPcolor] (0.3,-0.3) circle (0.04);
}

\newcommand{\Crossing}{\KP{\drawKPcirc}}
\newcommand{\KPX}{\KP{\drawKPX}}
\newcommand{\KPdots}{\KP{\drawKPfourdots}}

\newcommand{\KPV}{\KP{\drawKvertical}}
\newcommand{\KPH}{\KP{\drawKhorizontal}}

\newcommand{\KPfaceA}{\KProt{0}{\drawKPfaceLeft}}   
\newcommand{\KPfaceB}{\KProt{0}{\drawKPfaceRight}}  
\newcommand{\KPfaceC}{\KProt{90}{\drawKPfaceLeft}}
\newcommand{\KPfaceD}{\KProt{90}{\drawKPfaceRight}}

\newcommand{\KPbrokenXA}{\KProt{0}{\drawKPbrokenX}}
\newcommand{\KPbrokenXB}{\KProt{90}{\drawKPbrokenX}}
\newcommand{\KPbrokenXC}{\KProt{180}{\drawKPbrokenX}}
\newcommand{\KPbrokenXD}{\KProt{270}{\drawKPbrokenX}}

\title{On minimal projections of Seifert surfaces}

\author{Sebastian Baader, Jasmin J\"org, Josefina Villar}

\thanks{This project was supported by ANR-SNF Grant number 200021E\_238147 (SUGAR)}

\begin{document}

\begin{abstract} We study the crossing number of Seifert surfaces, defined by minimising band crossings in projections of surfaces without vertical tangent. Lower bounds are given in terms of the smooth 4-genus and the degree of the Jones polynomial. Both of these bounds turn out to be sharp on interesting families of Seifert surfaces, in particular on all fibre surfaces of positive braid knots. 
\end{abstract}

\maketitle

\section{Introduction}

\begin{figure}[htb]
\includegraphics[scale=1.0]{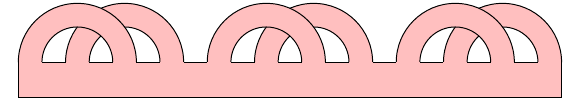}
\caption{Seifert surface with $c(\Sigma)=g(\Sigma)=3$}
\label{handlebody}
\end{figure}

Seifert surfaces in 3-space were originally designed to study covering spaces of link exteriors~\cite{S}. Their primary purpose never ceased to be a tool for studying their boundary links. In this paper, we make an exception and put the main focus on the surfaces themselves, rather than their boundary links. As all compact surfaces with no closed component, Seifert surfaces can be decomposed into a finite union of annuli intersecting in discs. A remarkable consequence of this is that every Seifert surface in $\R^3$ is isotopic to a Seifert surface with nowhere vertical tangent. This is indeed true for all annuli in $\R^3$, independent of their knotting and framing, and easily extends to all Seifert surfaces. Even more, we can ask that the projection of a Seifert surface to the horizontal plane is an embedding, away from finitely many squares where pairs of bands cross, as observed by Fox \cite[p.~151]{F}; see also \cite{R1}. We say that such a Seifert surface is in \emph{regular position}, its projection is regular, and call the squares in the projection \emph{band crossings}. A typical example of a Seifert surface with nowhere vertical tangent is a Legendrian ribbon with respect to the standard contact structure associated with the form $x dy+dz$ on $\R^3$, but not all Seifert surfaces are isotopic to Legendrian ribbons~\cite{BI}.
For a Seifert surface $\Sigma \subset \R^3$, we define its crossing number $c(\Sigma)$ to be the minimal number of band crossings, among all its regular projections. We observe that a Seifert surface $\Sigma \subset \R^3$ with $c(\Sigma)=n$ can be transformed into a planar surface by cutting it along $n$ relative arcs near its band crossings. As a consequence, the genus of a Seifert surface is a lower bound for its crossing number: $c(\Sigma) \geq g(\Sigma)$. This inequality can be sharp, see Figure~\ref{handlebody}.

Recalling that the Seifert genus $g(K)$ of a knot $K$ is the minimal genus among all Seifert surfaces $\Sigma \subset \R^3$ with $\partial \Sigma=K$, we immediately obtain the following knot-theoretic version of the above inequality: $c(\Sigma) \geq g(K)$.

As we will see, upon replacing the Seifert genus $g(K)$ by the smooth 4-dimensional genus $g_s(K)$, we obtain an improved inequality, which turns out to be sharp for an interesting family of Seifert surfaces.

\begin{theorem}
Let $\Sigma \subset \R^3$ be any Seifert surface with a connected boundary knot $K=\partial \Sigma$. Then
$$c(\Sigma) \geq 2g_s(K).$$
\label{4genus}
\end{theorem}

\begin{corollary}
Let $\Sigma \subset \R^3$ be the canonical fibre surface of a positive braid knot $K=\partial \Sigma$. Then
$$c(\Sigma)=2g(\Sigma)=2g_s(K).$$
\label{positive}
\end{corollary}

Just as the genus of a knot bounds the crossing number of all its Seifert surfaces, its own minimal crossing number does so. In order to see this, let us consider a regular projection of a Seifert surface $\Sigma \subset \R^3$ with $n$ band crossings. If the minimal crossing number of the boundary link happens to be $4n$, then the minimal crossing number of the Seifert surface is $n$. In fact, we can do slightly better:
$$c(\Sigma) \geq \frac{c(\partial \Sigma)}{4}.$$

It is natural to probe this with known crossing number bounds, in particular with the famous one coming from the Jones polynomial. However, the latter works well for alternating links, while the links arising from regular projections of Seifert surfaces are far from being alternating. For example, if we apply the Jones polynomial bound to any Seifert surface $\Sigma$ of the torus knot $5_1$, we obtain $c(\Sigma) \geq \frac{5}{4}$, i.e. $c(\Sigma) \geq 2$. This is not sharp, regardless of the Seifert surface, by the bound of Theorem~\ref{4genus}: $c(\Sigma) \geq 2g_s(\partial \Sigma)=2g_s(5_1)=4$. Interestingly, there is an alternative way of bounding the crossing number of Seifert surfaces by the Jones polynomial, denoted by $V_K(t)$. We use the convention that leads to $V_{3_1}(t)=t+t^3-t^4$ for the positive trefoil knot~$3_1$. 

\begin{theorem}
Let $\Sigma \subset \R^3$ be any Seifert surface with boundary link $L=\partial \Sigma$ consisting of $k$ components. Then
$$c(\Sigma) \geq \left \lceil \frac{\deg( V_L(t))}{2}-\frac{k-1}{4} \right \rceil.$$
\label{Jones}
\end{theorem}

\begin{corollary}
Let $\Sigma \subset \R^3$ be the minimal genus Seifert surface of a positive alternating knot $K=\partial \Sigma$ with minimal crossing number $c(K)$ and Seifert genus $g(K)$. Then
$$\frac{1}{2}(c(K)+g(K)) \leq c(\Sigma) \leq \frac{1}{2}(c(K)+2g(K)-1).$$
\label{alternating}
\end{corollary}

The lower bound follows directly from Theorem~\ref{Jones}, whereas the upper bound relies on a diagrammatic construction which results in the proposition below. Note that for $g(K)=1$, both bounds coincide, in particular for positive twist knots. 

In the following proposition, we give an upper bound for the crossing number of a diagram surface, i.e.\ a surface $\Sigma$ obtained via Seifert's algorithm from a diagram $D$ of its boundary knot $K= \partial \Sigma$. We let $s(D)$ denote the number of Seifert circles, and $s^+(D)$ and $s^-(D)$ the number of positively and negatively oriented Seifert circles, respectively.

\begin{proposition} \label{upperbound}
    Let $\Sigma\subset \R^3$ be a diagram surface of a non-split link $L=\partial\Sigma$, obtained from a diagram $D$ with crossing number $c(D)$. If there is no Seifert circle containing all other circles, then
    \[c(\Sigma) \leq c(D)-\max\{s^+(D), s^-(D)\}.\]
    Otherwise,
    \[c(\Sigma) \leq c(D)-\max\{s^+(D), s^-(D)\} +1.\]        
\end{proposition}

In the proof we will describe a procedure to bring a diagram surface into regular position with $c(D)-\max\{s^+(D), s^-(D)\}$ band crossings.
In the case of special alternating knots, the above bounds yield the upper bound of Corollary~\ref{alternating}.

As one might guess from the two corollaries, the bounds coming from the 4-genus and from the Jones polynomial are somewhat complementary. For example, the degree of the Jones polynomial tends to infinity on positive twist knots with increasing crossing number, while their 4-genus is constantly one. On the other hand, the knot $K=11n19$ has $g_s(K)=2$ and 
$\deg(V_K(t))=2$ (here we use the convention to maximize the degree of the Jones polynomial among the two mirror versions of $K$), showing that the 4-genus bound can be four times better than the Jones polynomial bound. 

Before we dive into details, we would like to mention related work. First, there is a vast literature on the crossing number of embedded graphs, including very recent results based on the theory of adequate links~\cite{FH}. There is a famous crossing lemma for graphs; see~\cite{Sz} for a great overview. This is related to the crossing number of Seifert surfaces, since these retract to a spine which is a finite graph, turning the band crossings into edge crossings. However, we should keep in mind that the spine of a surface does not contain any information about the framing of the surrounding surface, so we should really consider ribbon graphs embedded in $\R^3$, and an appropriate version of crossing number for those. Secondly, the idea to use the Jones polynomial for questions about surfaces appears in Eisermann's work on the Jones polynomial of ribbon links~\cite{E}, as well as in recent work of Friedl et al., in which they bound the ribbon number of ribbon knots~\cite{FMZ}, based on Eisermann's results. Finally, the concept of a band crossing implicitly appears in Murakami and Nakanishi's work, in the guise of an unknotting operation~\cite{MN}.

The remaining part of this manuscript has four sections, containing, in this order: basic considerations on the crossing number of surfaces; a proof of the 4-genus bound and its application; proofs of the Jones polynomial bound and of the upper bound for diagram surfaces, together with their applications; and a detailed analysis of an infinite family of embedded pairs of pants. We also include in the Appendix a table with bounds on the crossing number of the minimal genus Seifert surfaces of alternating knots with up to 8 crossings.

\subsection*{Acknowledgements}

The authors would like to thank Danica Kosanovi\'c for reading and commenting on a preliminary draft of this paper.

\subsection*{AI disclosure statement}

No AI was used at any step of preparing this article.

\section{Framing and crossing number}

From the topological viewpoint, the most elementary Seifert surfaces to study are embedded annuli $A \subset \R^3$. They are classified, up to isotopy, by the knot type of their core curve, and by their framing $\text{fr}(A) \in \Z$, usually defined as the linking number of their two boundary curves with parallel orientations. A quick glance at an embedded Hopf band, realised as an almost flat surface along a figure eight with one band crossing, reveals that a band crossing contributes precisely plus or minus one to the framing. This implies $c(A) \geq |\text{fr}(A)|$. As an example, let $D$ be a positive knot diagram with $n$ positive crossings. Then the embedded annulus $A \subset \R^3$ defined by $D$ via blackboard framing satisfies $c(A)=|\text{fr}(A)|=n$.

It is tempting to believe that the crossing number of more complicated Seifert surfaces can be bounded by the framing of their unknotted subannuli. However, this is wrong, as shown by the following example. Let $T \subset \R^3$ be the genus one Seifert surface with trivial boundary knot, consisting of two flat annuli meeting in a square, similar to Figure~\ref{handlebody}, for $g=1$ instead of~$3$.
On that surface, consider an embedded annulus $A_n \subset T$ that winds $n$ times around one annulus, and once around the other. The core curve of $A_n$ is a torus knot of type $T(n,1)$, that is, a trivial knot. In contrast, its framing is $n$, showing that the Seifert surface $T$ contains unknotted subannuli with arbitrarily high framing, despite having crossing number $c(T)=1$.

\begin{figure}[htb]
\includegraphics[scale=1.0]{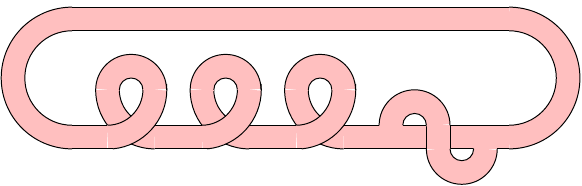}
\caption{Seifert surface of positive twist knot $7_2$}
\label{twistknot}
\end{figure}

As a consequence, it is a non-trivial problem to determine the crossing number of genus one Seifert surfaces, even in the simplest case of a highly twisted annulus with a Hopf band plumbed on top, see Figure~\ref{twistknot}. Luckily, this is precisely the type of surface for which Corollary~\ref{alternating} allows us to determine the crossing number. For example, the Jones polynomial bound applied to the positive twist knot $7_2$ reveals that the Seifert surface $\Sigma$ depicted in Figure~\ref{twistknot} has minimal crossing number:
$$c(\Sigma) \geq \frac{1}{2} \deg(V_{7_2}(t))=4.$$

When passing to Whitehead doubles of non-trivial knots, both our bounds fail quite obviously. In some cases, the methods developed by Kalfagianni and Lee for the crossing number of untwisted Whitehead doubles of adequate knots still yield precise bounds on the crossing number of their canonical Seifert surface~\cite{KL}. Indeed, the crossing number of these specific Whitehead doubles is shown to be $4c(K)+2$, where $c(K)$ is the crossing number of the companion adequate knot~$K$, provided that the adequate diagram of $K$ has writhe zero. This implies $c(\Sigma) \geq \frac{1}{4} (4c(K)+2)$, thus $c(\Sigma)=c(K)+1$ for their canonical Seifert surface~$\Sigma$. Here again, as in a result mentioned in the introduction, Thistlethwaite's concept of adequate links plays an essential role~\cite{T}. Working without this special condition seems much harder. In particular, determining the crossing number of general Whitehead doubles is an open problem. We do not expect the crossing number of their canonical Seifert surfaces to be easier to determine.

\section{4-genus and crossing number}

In this section, we derive a lower bound for the crossing number of Seifert surfaces, in terms of the smooth genus of the boundary knot. We then apply this bound to positive braid knots to obtain Corollary~\ref{positive}. Recall that the smooth 4-genus $g_s(K)$ of a knot $K \subset S^3$ is defined to be the minimal genus among all connected compact orientable surfaces $X \subset B^4$ smoothly and properly embedded in the 4-ball $B^4$ with boundary $\partial X=K \subset \partial B^4=S^3$. We need nothing more in order to derive the inequality
$c(\Sigma) \geq 2g_s(\partial \Sigma)$ for Seifert surfaces $\Sigma$ with connected boundary $\partial \Sigma$.

\begin{proof}[Proof of Theorem~\ref{4genus}]
Let $\Sigma \subset \R^3$ be a Seifert surface in regular position with $n=c(\Sigma)$ band crossings and connected boundary knot $K=\partial \Sigma$. As pointed out in the introduction, the surface $\Sigma$ can be transformed
into a planar surface $Z \subset \R^2$ by cutting it along $n$ relative arcs near its band crossings. The boundary link $L=\partial Z$ is thus a trivial link with $m$ components. We observe that every single cutting operation has the effect of an oriented saddle move on the boundary link, see Figure~\ref{saddlemove}.

\begin{figure}[htb]
\includegraphics[scale=1.0]{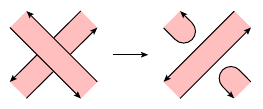}
\caption{saddle move near a band crossing}
\label{saddlemove}
\end{figure}

As a consequence, the number of components of the link $L$ satisfies $1 \leq m \leq n+1$. Moreover, elementary Morse theory provides us with a smooth cobordism $Y \subset \R^3$ of Euler characteristic $-n$ with boundary $K \cup L$. Indeed, a saddle move corresponds to passing through the zero level of the Morse function  $f(x,y)=x^2-y^2$; the level sets below and above zero are related by glueing in a pair of pants. Each of these $n$ pairs of pants contributes $-1$ to the Euler characteristic of $Y$. From now on, we view $\R^3$ as a subset of the boundary of the 4-ball $S^3=\partial B^4$. By capping off the $m$ trivial components of $L$ with discs in $B^4$, we obtain a smooth surface $X \subset B^4$ with boundary knot $K$, whose Euler characteristic $\chi(X)=m-n$ satisfies $1-n \leq \chi(X) \leq 1$. Since the boundary of $X$ is connected, this implies
$2g(X) \leq n$, in turn
$$c(\Sigma)=n \geq 2g(X) \geq 2g_s(K).$$
\end{proof}

\begin{remark}
The reader might be fooled into believing that the above proof also works with the 4-genus replaced by the Seifert genus. However, the procedure of capping off causes intersections with the cobordism $Y$ in 3-space, in general. Perhaps more convincingly, here is a concrete example: Figure~\ref{knot62} shows a minimal Seifert surface $\Sigma$ for the knot $6_2$ with $3$ band crossings, which is minimal, since
$$c(\Sigma) \geq \frac{1}{2} \deg(V_{6_2}(t))=\frac{5}{2}.$$
The knot $6_2$ satisfies $g_s(6_2)=1$ and $g(6_2)=2$, therefore
$$2g_s(6_2) < c(\Sigma)<2g(6_2).$$

\begin{figure}[htb]
\includegraphics[scale=1.0]{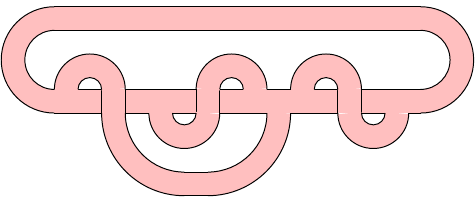}
\caption{Seifert surface for the knot $6_2$}
\label{knot62}
\end{figure}
\end{remark} 

\begin{figure}[htb]
\includegraphics[scale=0.7]{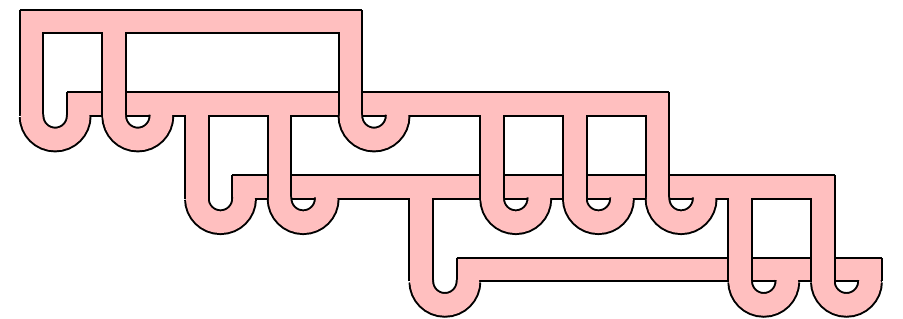}
\caption{Fibre surface of knot $11n77$}
\label{fibre}
\end{figure}

\begin{proof}[Proof of Corollary~\ref{positive}]
Let $\beta \in B_n$ be a positive braid of length $l$, i.e. a product of $l$ standard generators $\sigma_1, \ldots, \sigma_{n-1} \in B_n$. We assume that the closure $K=\hat{\beta} \subset \R^3$ is a knot. The canonical Seifert surface $\Sigma \subset \R^3$ associated with the closed braid $\hat{\beta}$ is a fibre surface of genus $g(\Sigma)=\frac{1}{2}(1+l-n)$. The slice-Bennequin inequality for positive braid knots implies
$$g_s(K)=\frac{1}{2}(1+l-n),$$
hence $g(\Sigma)=g_s(K)$. Originally, the slice-Bennequin inequality was derived by Rudolph as a consequence of the local Thom conjecture~\cite{R2}. Now Theorem~\ref{4genus} implies
$$c(\Sigma) \geq 2g_s(K)=1+l-n,$$
so we are left to show that $\Sigma$ admits a regular position with $1+l-n$ crossings. In order to see this, we first modify the braid $\beta$ by elementary conjugation, i.e. by operations of the kind $\sigma_i \alpha \rightarrow \alpha \sigma_i$. As the closure of $\beta$ is a knot, it must contain the generator $\sigma_1$, which can be put in front by finitely many elementary conjugations. Even more, we can modify $\beta$ by elementary conjugations so that the first occurrence of the generators $\sigma_1,\sigma_2,\ldots,\sigma_{n-1}$ is precisely in that order. We call a positive braid with that property a staircase braid. For example, say that $\beta=\sigma_1^a \beta_1 \sigma_2 \beta_2$, where $\beta_1$ contains no generator $\sigma_2$. Then $\sigma_1$ and $\beta_1$ commute, and thus $\beta$ is elementary conjugate to $\sigma_1^a \sigma_2 \beta_2 \beta_1$. Formally, the statement follows by induction on the number of strands~$n$. We conclude the proof by observing that a positive staircase braid $\beta \in B_n$ with $l$ generators has a fibre surface with $l-(n-1)$ crossings; one for each generator, except for the first occurrence of each generator. This is illustrated in Figure~\ref{fibre} for the braid
$$\sigma_1^2 \sigma_2^2 \sigma_1 \sigma_3 \sigma_2^3 \sigma_3^2 \in B_4,$$
whose closure is the knot $11n77$, also known as the simplest hyperbolic slalom divide knot~\cite{A}.
\end{proof}

\section{Jones polynomial and crossing number}

We recall that the Kauffman bracket of a link diagram, denoted $\langle \,\cdot \,\rangle$, is defined by the following three properties:
\begin{enumerate} 
    \item $\langle \bigcirc \rangle =1$ \label{K1},
    \item  $\langle \Crossing \rangle = A\langle \KPH \rangle +A^{-1} \langle \KPV \rangle$ \label{K2},
    \item $\langle \bigcirc \sqcup L \rangle = (-A^2 - A^{-2}) \langle L \rangle$. \label{K3}
\end{enumerate}
For a link $L$ with diagram $D$ of writhe $w(D)$, replacing $A$ by $t^\frac{1}{4}$ in $(-A)^{3w(D)}\langle D \rangle$, yields the Jones polynomial $V_L(t)$ \cite{J, K}. Note that from property~\eqref{K3} it follows that the Kauffman bracket of $k$ disjoint circles is given by $(-A^2 - A^{-2})^{k-1}$.

\begin{proof}[Proof of Theorem~\ref{Jones}]
    Let $\Sigma$ be a Seifert surface in regular position with $n$ crossings. Let $k$ be the number of components of the boundary link $L=\partial\Sigma$. We consider the Kauffman bracket for the diagram $D$ of $L= \partial \Sigma$ coming from the regular projection. By replacing all $4n$ crossings ($\Crossing$) with $A$-resolutions ($\KPH$), we get a diagram consisting of $s$ circles.

    \emph{Claim:} $s\leq 2n+k$
    
    Each band crossing of $\Sigma$ involves $4$ crossings of $D$. Replacing all four of those crossings by $A$-resolutions corresponds to replacing the left-hand picture in Figure~\ref{fig:A resolutions} by the right-hand one. We show that performing this operation on one band crossing, while leaving all the rest unchanged, increases the number of components by at most 2. The claim then follows by induction on $n$. To see this, we consider Figure~\ref{fig:A resolutions}. In each band crossing, four arcs of the boundary are involved. Therefore, the number of components increases by at most 3. It is sufficient to exclude the case where the four arcs in the left-hand image are part of the same boundary component of $\Sigma$, and in the right-hand image the arcs belong to four distinct components. Keeping track of how the endpoints of the arcs must connect, we see that if the four arcs in the right-hand image are part of four distinct components, then in the left-hand image they are part of two distinct components. This finishes the proof of the claim.

    \begin{figure}
        \centering
        \includegraphics[width=0.25\linewidth]{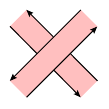}
        \includegraphics[width=0.25\linewidth]{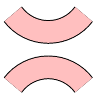}
        \caption{$A$-resolution of a band crossing}
        \label{fig:A resolutions}
    \end{figure}

    The term of the Kauffman bracket obtained by replacing all crossing by $A$-resolutions is of the form $A^{4n}(-A^2-A^{-2})^{s-1}$, so has degree ${4n+2(s-1)}$. In fact, any state results in a term of degree at most $4n+2(s-1)$. Indeed, if one $A$-resolution is replaced by an $A^{-1}$-resolution, leaving the rest unchanged, the first factor in the term is replaced by $A^{4n-2}$. The number of circles $s$ increases or decreases by one, so the second factor is replaced by $(-A^2-A^{-2})^{s}$ or $(-A^2-A^{-2})^{s-2}$. Altogether this means that the term has degree at most $4n-2+2s = 4n+2(s-1)$. Step by step replacing $A$-resolutions by $A^{-1}$-resolutions, proves that any term of the Kauffman bracket has degree at most $4n+2(s-1)$.

    Finally, together with the claim, this means    
    \[\deg(\langle\partial \Sigma \rangle) \leq  4n+2(s-1) \leq 8n +2(k-1).\] 
    Replacing $A$ by $t^{1/4}$, using $w(D)=0$, and rearranging the terms yields:
    \[ n \geq \frac{\deg(V_L(t))}{2}-\frac{k-1}{4}.\]
\end{proof}

In the following, we give a proof of Proposition~\ref{upperbound}, by describing a procedure to bring a diagram surface $\Sigma$ in regular position with at most $c(D)-\max\{s^+(D), s^-(D)\}$, respectively $c(D)-\max\{s^+(D), s^-(D)\}+1$, band crossings. 

\begin{proof}[Proof of Proposition~\ref{upperbound}]
    We recall that the surface $\Sigma$ obtained from the diagram $D$ via Seifert's algorithm consists of $s(D)$ disks, together with $c(D)$ half-twisted bands corresponding to crossings \cite{S}. 

     Among the $s(D)$ circles bounding the disks, $s^+(D)$ of them are positively oriented and $s^-(D)$ are negatively oriented. One of the two orientations occurs $\max\{s^+(D), s^-(D)\}$ times; we consider the disks with boundary circles of that orientation to be ``facing the wrong way'' and all others to be ``facing the right way''. In a first step, we contract all disks to a neighbourhood of their boundary, as illustrated in Figure~\ref{fig:contract}. The contracted disk has a small gap between two crossings. We are free to choose between which two crossings this gap occurs. This is a choice we will specify later.

    \begin{figure}[ht]
        \centering 
        \includegraphics[width=0.7\linewidth]{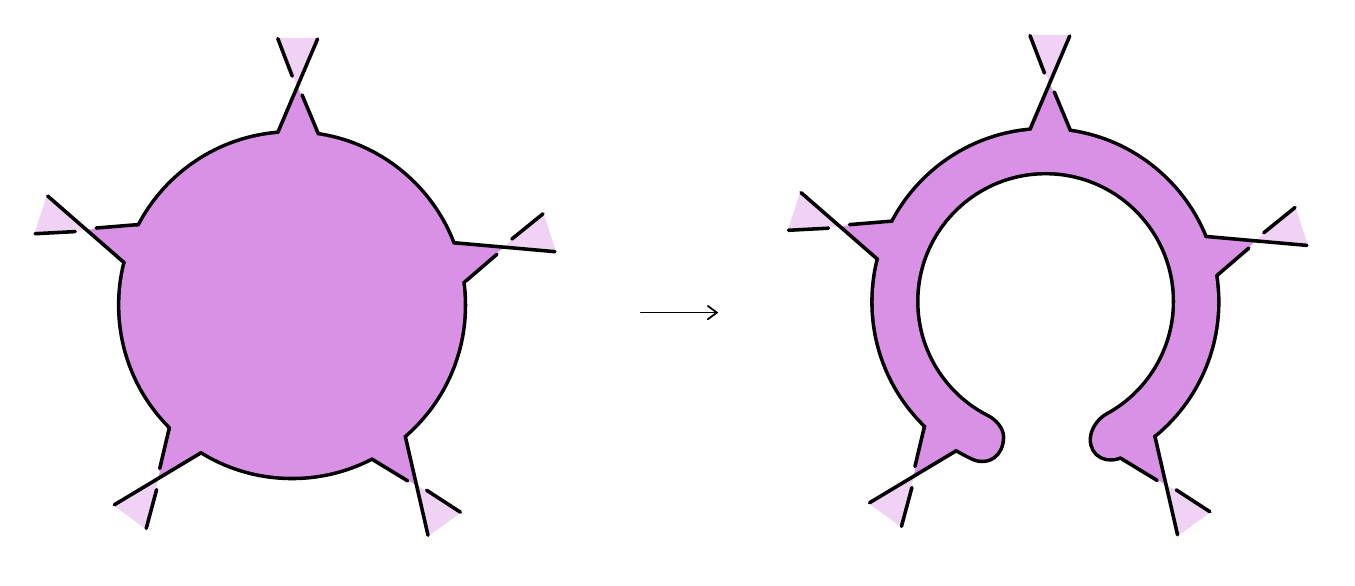}
        \caption{Contracting circles}
        \label{fig:contract}
    \end{figure}
     
    The procedure is simple: We flip all the disks facing the wrong way to face the right way and straighten the bands into band crossings, see Figure~\ref{fig:crossing}. This brings the surface into regular position with $c(D)$ band crossings. Finally, we claim that for each of the $\max\{s^+(D), s^-(D)\}$ flipped disks, we may remove one band crossing. There is one exception to this: If one of the circles contains all other circles in its interior, and that disk is being flipped, we cannot remove a band crossing for that circle. This leads to the two cases in the proposition.
 
    More precisely, consider a circle $C$ that is the boundary of a disk facing the wrong way. Suppose there exists a crossing connecting $C$ to a circle $C'$ lying on the outside of $C$. Depending on whether or not the orientations of $C$ and $C'$ are the same, either both disks are flipped or just one of them. The two cases are illustrated at the top and bottom of Figure~\ref{fig:crossing}, respectively, where $C$ bounds the left-hand disk. Either way, we see in Figure~\ref{fig:removing} that choosing the gap of the contracted disk to be next to that crossing, carefully choosing the side of the crossing, indeed allows us to remove that band crossing.
    Now suppose there exists no crossing connecting $C$ to a circle on its exterior. Since $\partial\Sigma$ is non-split, all other circles must then lie in the interior of $C$. In this case, $C$ would bound the right-hand disk in the rightmost picture of Figure~\ref{fig:crossing}, so shrinking this disk would not remove any band crossing, as in the proof of Corollary~\ref{positive} for positive braids. Since there is at most one such circle, we have removed $\max\{s^+(D), s^-(D)\}$ or $\max\{s^+(D), s^-(D)\}-1$ band crossings, depending on whether such a circle exists.

Since at least $\frac{s(D)}{2}$ circles have been flipped, this results in at most $c(K)-\frac{s(D)}{2}$ band crossings.

    \begin{figure}[ht]
        \centering
        \includegraphics[width=0.7\linewidth]{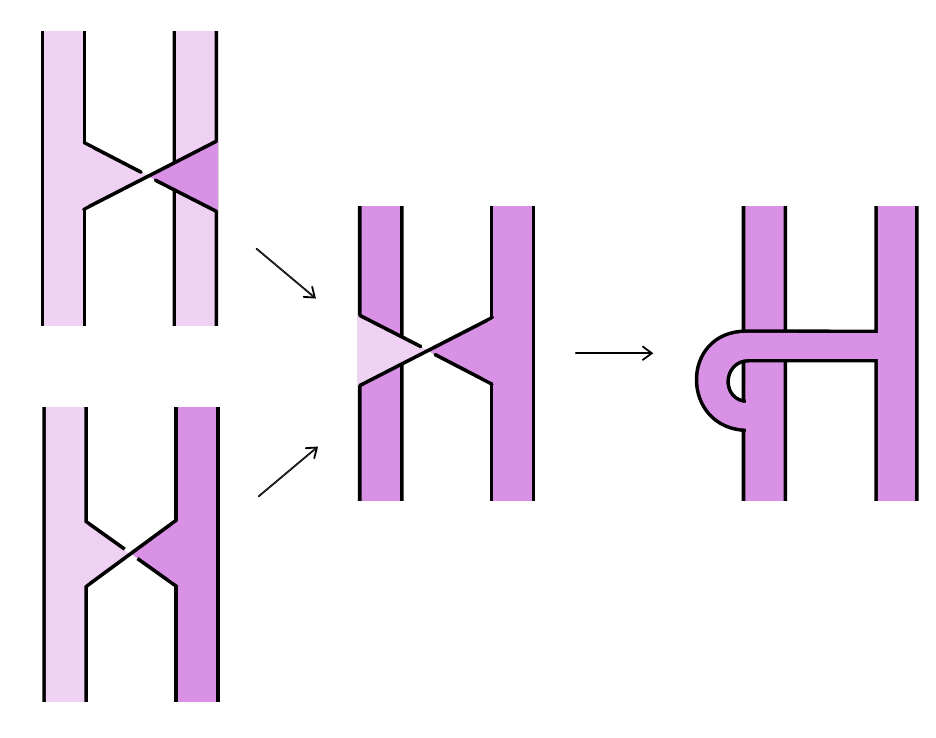}
        \caption{Flipping disks and bringing a crossing in regular position}
        \label{fig:crossing}
    \end{figure}

    \begin{figure}[ht]
        \centering
        \includegraphics[width=0.55\linewidth]{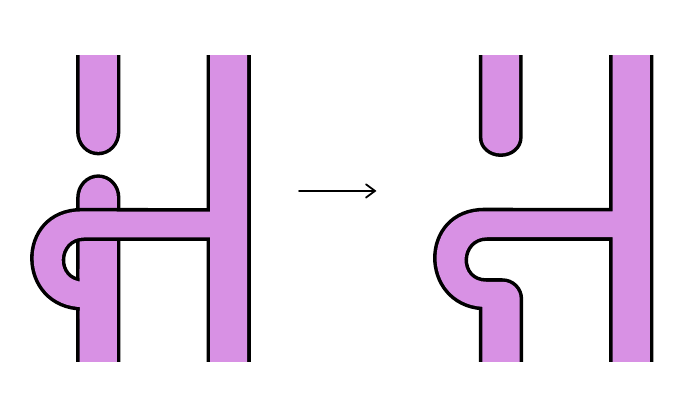}
        \caption{Removing a band crossing}
        \label{fig:removing}
    \end{figure}
    \end{proof}

\begin{remark}
    The above procedure can be improved whenever the gap of a contracted disk can be chosen to lie between two band crossings that curl outward in opposite directions, away from the gap. In this case, the two crossings can be removed.  
\end{remark}

In the remainder of this section, we give a proof of Corollary~\ref{alternating}.
\begin{proof}[Proof of Corollary~\ref{alternating}]
    Let $\Sigma$ be the minimal genus Seifert surface of a positive alternating knot $K=\partial \Sigma$, obtained via Seifert's algorithm from a minimal diagram $D$ of $K$.
    
    The lower bound is a consequence of Theorem~\ref{Jones}. To see this, let
    \[
    Span(V_K(t)) =  \max \deg V_K(t) - \min \deg V_K(t)
    \]
    denote the span of the Jones polynomial of $K$. Since $K$ is a positive alternating knot, $\min \deg V_K(t) = g(K)$ and $Span(V_K(t)) = c(K)$, by Theorem C of \cite{M} and Theorem 2 of \cite{M2}. Then,
    \[
    \deg (V_K(t)) = c(K) + g(K)
    \]
    and the lower bound follows from Theorem~\ref{Jones}.

    The upper bound is a consequence of Proposition~\ref{upperbound} (since $K$ is positive alternating, we may assume $D$ satisfies the conditions of the first case): For diagram surfaces we have $1-2g(D) = s(D)-c(D)$. Since $\Sigma$ has minimal genus and $D$ has minimal crossing number, this means $s(D)= 1-2g(K)+c(K)$. Moreover, we note that $\max\{s^+(D), s^-(D)\} \geq \frac{s(D)}{2}$. All combined, this yields the upper bound
    \[c(\Sigma) \leq c(K)-\frac{s(D)}{2} = \frac{1}{2}(c(K) + 2g(K) -1).\]
   \end{proof}

\section{Pairs of pants}

\begin{figure}[htb]
\includegraphics[scale=1.0]{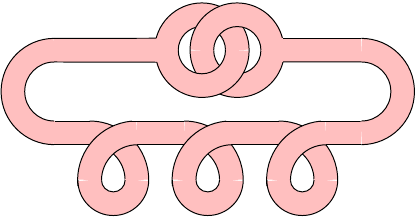}
\caption{Embedded pair of pants $P_3$}
\label{pants1}
\end{figure}

\begin{figure}[htb]
\includegraphics[scale=1.0]{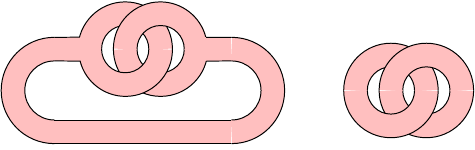}
\caption{Embedded pairs of pants $P_0$ and $P_{\infty}$}
\label{pants2}
\end{figure}

We consider an infinite family of embedded pairs of pants $\{P_n\}_{n\in\mathbb{N}}$,
where $P_0$ is the surface shown in Figure \ref{pants2}, and for each $n\geq 1$, the surface $P_n$ is obtained from $P_0$ by adding $n$ twists, as illustrated in Figure \ref{pants1}. The boundary link $L_n = \partial P_n$ has $3$ components whose linking number does not depend on $n$. For that reason, there is no evident topological lower bound on the crossing number of $P_n$. We will show that the bound obtained in Theorem~\ref{Jones} is sharp for this family of surfaces.

To this end, we introduce a convenient method for computing the Jones polynomial of the boundary of a Seifert surface by simultaneously resolving four crossings. Since the writhe of $\partial \Sigma$ is always zero, its Jones polynomial coincides with its Kauffman bracket after replacing $A$ with~ $t^{\frac{1}{4}}$.

\begin{figure}
    \centering
    \includegraphics[width=0.15\linewidth]{Figures/state3.pdf}
    \includegraphics[width=0.15\linewidth]{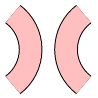}
    \includegraphics[width=0.16\linewidth]{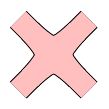}
    \includegraphics[width=0.17\linewidth]{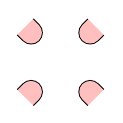}
    \includegraphics[width=0.15\linewidth]{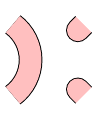}
    \includegraphics[width=0.15\linewidth]{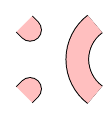}
    \includegraphics[width=0.15\linewidth]{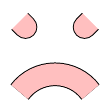}
    \includegraphics[width=0.15\linewidth]{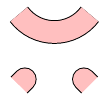}
    \includegraphics[width=0.16\linewidth]{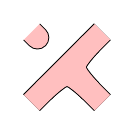}
    \includegraphics[width=0.16\linewidth]{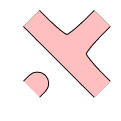}
    \includegraphics[width=0.16\linewidth]{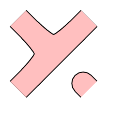}
    \includegraphics[width=0.16\linewidth]{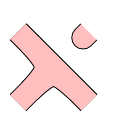}

    \caption{Resolving a band crossing}
    \label{fig:states}
\end{figure}

Fix a neighbourhood of a band crossing of $\Sigma$. We denote by $\langle \Crossing \rangle$
the Kauffman bracket of $\partial\Sigma$, where the neighbourhood of the band crossing is represented by $\Crossing$. For each diagram appearing in Figure~\ref{fig:states}, we denote by
\[
\langle \KPH \rangle,
\langle \KPV \rangle,
\langle \KPX \rangle,
\langle \KPdots \rangle,
\langle \KPfaceA \rangle,
\langle \KPfaceB \rangle,
\langle \KPfaceC \rangle,
\langle \KPfaceD \rangle,
\langle \KPbrokenXC \rangle,
\langle \KPbrokenXD \rangle,
\langle \KPbrokenXA \rangle,
\langle \KPbrokenXB \rangle
\]
the Kauffman brackets of the link diagrams obtained by replacing the chosen neighbourhood with the corresponding diagrams. 

\begin{lemma}
Let $\Sigma$ be a Seifert surface in regular position. Then the Kauffman bracket of $\partial \Sigma$ satisfies
\[
\begin{aligned}
\langle \Crossing \rangle =\;&
A^4 \langle \KPH \rangle 
+ A^{-4} \langle \KPV \rangle  
+ (A^2 + A^{-2}) \langle \KPX \rangle \\
&+ A^2\bigl(
\langle \KPfaceC \rangle 
+ \langle \KPfaceD \rangle
\bigr)
+ A^{-2}\bigl(
\langle \KPfaceA \rangle 
+ \langle \KPfaceB \rangle
\bigr) \\
&+ \langle \KPbrokenXA \rangle   
+ \langle \KPbrokenXB \rangle  
+ \langle \KPbrokenXC \rangle  
+ \langle \KPbrokenXD \rangle  
+ \langle \KPdots \rangle .
\end{aligned}
\]
\end{lemma}

\begin{proof}
    The result follows immediately from successive applications of the skein relation for the Kauffman bracket, resolving the four crossings one at a time, starting with the lower right crossing.
\end{proof}

Applying the previous lemma to the surfaces in Figure \ref{pants2}, we compute the Jones polynomials of their boundary:
\begin{equation}\label{base case}
    \begin{aligned}
        V_{L_0}(t) 
        &= t^4 + t^2 + 2, \\
        V_{L_\infty}(t)
        &= -t^{\frac{7}{2}} - t^{\frac{3}{2}} - 2t^{\frac{1}{2}}
           -2t^{-\frac{1}{2}} - t^{-\frac{3}{2}} - t^{-\frac{7}{2}}.
    \end{aligned}
\end{equation}

Observe that the regular projection of $P_0$ has $2$ crossings, hence $c(P_0) \leq 2$. The reverse inequality follows from the Jones polynomial bound. Therefore,
\[
c(P_0)= \left \lceil \frac{\deg (V_{L_0})-1}{2} \right \rceil.
\]

More generally, the following result holds.

\begin{proposition}
    The family of surfaces $\{P_n\}_n$ satisfies equality in Theorem~\ref{Jones}, namely
    \[
    c(P_n) = \left \lceil \frac{\deg (V_{L_n})-1}{2} \right \rceil.
    \]
\end{proposition}

\begin{proof}
    The first equation of \eqref{base case} shows that $P_0$ satisfies the desired equality and that $\deg (V_{L_0}) > \deg (V_{L_\infty})$. Let $n\geq 1$. Applying the skein relation for the Jones polynomial at the first crossing in the chain of $n$ twists yields
    \begin{equation}\label{skein relation Pn}
        V_{L_n} = t^2 V_{L_{n-1}} + \left(t^{\frac{3}{2}} - t^{\frac{1}{2}}\right) V_{L_\infty}.
    \end{equation}
   Induction on $n$ then shows, first, that $\deg (V_{L_n}) > \deg (V_{L_\infty})$ holds, and second, that
    \[
    \deg (V_{L_n}) = 2n + \deg (V_{L_0}).
    \]
    Consequently,
    \[
    \left \lceil \frac{\deg (V_{L_n})-1}{2} \right \rceil = n + 2.
    \]
    
    From the construction, we have $c(P_n) \leq n+2$, while the reverse inequality follows from Theorem~\ref{Jones}. Hence,
    \[
        c(P_n) = n + 2 = \left \lceil \frac{\deg (V_{L_n})-1}{2} \right \rceil,
    \]
    as claimed.
\end{proof}

\begin{remark}
    Using equation \eqref{skein relation Pn} we obtained the following closed formula for $V_{L_n}$:
    \begin{equation}
        V_{L_n}(t)= t^{2n}V_{L_0}(t) +  \left(t^{\frac{3}{2}} - t^{\frac{1}{2}}\right) V_{L_\infty}(t)\frac{1-t^{2n}}{1-t^2},
    \end{equation}
    yielding an explicit expression for $V_{L_n}(t)$ when combined with \eqref{base case}.
\end{remark}

In principle, one could construct similar families of surfaces $\{S_n\}_{n \in \mathbb{N}}$ attaining the lower bound of Theorem \ref{Jones}, starting from a surface $S_0$ for which equality holds and such that cutting a band produces a surface $S_\infty$ (not necessarily connected) satisfying $\deg( V_{S_0}) > \deg (V_{S_\infty})$. One then defines $S_n$ to be the surface obtained from $S_0$ by adding $n$ twists, as we did for the family $\{P_n\}_n$.

\newpage
\newgeometry{centering, width=\textwidth, top=4.1cm, bottom=1cm}

\appendix

\section{Table}
Alternating knots admit a unique minimal genus Seifert surface, which can be obtained from any minimal crossing diagram as a diagram surface. The following table shows the bounds for the band crossing number of the minimal genus Seifert surfaces of alternating knots up to 8 crossings, derived from Theorem~\ref{Jones}, Theorem~\ref{4genus} and Proposition~\ref{upperbound}.

\begin{table}[h]

\centering
    \begin{tabularx}{1\textwidth} { 
   >{\centering\arraybackslash}t
   >{\centering\arraybackslash}s
   >{\centering\arraybackslash}t 
   >{\centering\arraybackslash}X 
   >{\centering\arraybackslash}X  }
    \toprule[1.2pt]
        Knot $K$ & $\frac{1}{2}\deg(V_K(t))$ & $2g_s(K)$ & Upper bound for  $c(\Sigma(K))$  & Possible values for $c(\Sigma(K))$  \\ \midrule[1.2pt]
        $3_1$ & 2 & 2 & 2 & 2  \\ \hline
        $4_1$ & 1 & 2 & 2 & 2  \\ \hline
        $5_1$ & 4 & 4 & 4 & 4  \\ \hline
        $5_2$ & 3 & 2 & 3 & 3  \\ \hline
        $6_1$ & 2 & 0 & 3 & $[2,3]$  \\ \hline
        $6_2$ & 3 & 2 & 4 & $[3,4]$  \\ \hline
        $6_3$ & 2 & 2 & 4 & $[2,4]$  \\ \hline
        $7_1$ & 5 & 6 & 6 & 6  \\ \hline
        $7_2$ & 4 & 2 & 4 & 4  \\ \hline
        $7_3$ & 5 & 4 & 5 & 5  \\ \hline
        $7_4$ & 4 & 2 & 4 & 4  \\ \hline
        $7_5$ & 5 & 4 & 5 & 5  \\ \hline
        $7_6$ & 3 & 2 & 4 & $[3,4]$  \\ \hline
        $7_7$ & 2 & 2 & 5 & $[2,5]$  \\ \hline
        $8_1$ & 3 & 2 & 4 & $[3,4]$  \\ \hline
        $8_2$ & 4 & 4 & 6 & $[4,6]$  \\ \hline
        $8_3$ & 2 & 2 & 4 & $[2,4]$  \\ \hline
        $8_4$ & 3 & 2 & 5 & $[3,5]$  \\ \hline
        $8_5$ & 4 & 4 & 6 & $[4,6]$  \\ \hline
        $8_6$ & 4 & 2 & 5 & $[4,5]$  \\ \hline
        $8_7$ & 3 & 2 & 6 & $[3,6]$  \\ \hline
        $8_8$ & 3 & 0 & 5 & $[3,5]$  \\ \hline
        $8_9$ & 2 & 0 & 6 & $[2,6]$  \\ \hline
        $8_{10}$ & 3 & 2 & 6 & $[3,6]$  \\ \hline
        $8_{11}$ & 4 & 2 & 5 & $[4,5]$  \\ \hline
        $8_{12}$ & 2 & 2 & 5 & $[2,5]$  \\ \hline
        $8_{13}$ & 3 & 2 & 5 & $[3,5]$  \\ \hline
        $8_{14}$ & 4 & 2 & 5 & $[4,5]$  \\ \hline
        $8_{15}$ & 5 & 4 & 5 & 5  \\ \hline
        $8_{16}$ & 3 & 2 & 6 & $[3,6]$  \\ \hline
        $8_{17}$ & 2 & 2 & 6 & $[2,6]$  \\ \hline
        $8_{18}$ & 2 & 2 & 6 & $[2,6]$ \\ \bottomrule[1.2pt]
    \end{tabularx}

\end{table}

\restoregeometry

\bigskip
\noindent
Mathematisches Institut, Universit\"at Bern, Sidlerstrasse 5, 3012 Bern, Switzerland

\bigskip
\noindent
\texttt{sebastian.baader@unibe.ch}

\smallskip
\noindent
\texttt{jasmin.joerg@unibe.ch}

\smallskip
\noindent
\texttt{josefina.villar@unibe.ch}

\end{document}